\documentclass[11pt, reqno]{amsart}

\usepackage{amssymb,latexsym,amsmath,amsfonts,amsthm}
\usepackage{mathrsfs}
\usepackage{graphicx}
\usepackage[usenames]{color}
\usepackage{hyperref}
\usepackage{comment}
\usepackage{enumitem}

\usepackage[T1]{fontenc}
\usepackage{lmodern}

\input{glyphtounicode}
\definecolor{DPurple}{rgb}{0.46,0.2,0.69}

\numberwithin{equation}{section}

\allowdisplaybreaks

\theoremstyle{definition}
\newtheorem{definition}{Definition}[section]

\theoremstyle{remark}

 \theoremstyle{plain}
\newtheorem{theorem}[definition]{Theorem}
\newtheorem{result}[definition]{Result}

\newtheorem{lemma}[definition]{Lemma}

\newtheorem{example}[definition]{Example}
\newtheorem{corollary}[definition]{Corollary}

\newcommand{\C}{\mathbb C}

\newcommand{\N}{\mathbb N}
\newcommand{\sconv}{\xrightarrow{\chi}}



\begin{document}

\title[Normal families]{Normality and the Sequence of Shared Functions}

\author{Gopal Datt}
\address{Department of Mathematics, Babasaheb Bhimrao Ambedkar University, Lucknow, India}
\email{ggopal.datt@gmail.com; gopal.du@bbau.ac.in}



\begin{abstract}
 In 2025, Wei, Li, and Xu extended Gu's normality criterion related to Hayman's alternative by considering a 
 locally convergent sequence of exceptional functions. In the present paper, we extend their results in two 
 directions. 
 First, we replace the omission condition by a weaker condition that allows sharing of functions. Secondly, under 
 suitable assumptions on the target functions, we allow the meromorphic functions to have zeros of high 
 multiplicity. Some examples are given to show the importance of the hypotheses in our results.
\end{abstract}
\maketitle

\vspace{-0.6cm}
\section{Introduction}\label{S:intro}

The theory of normal families, introduced by Montel, forms a cornerstone of geometric function theory 
and complex analysis. 
By definition, ``{\it a  family $\mathcal{F}$ of meromorphic functions 
defined in a domain $D \subset \C$ is said to be normal if every 
sequence in $\mathcal{F}$ contains a subsequence that converges spherically locally uniformly in $D$ to a
 meromorphic function or identically to $\infty$."}
 \smallskip

The following well-celebrated normality criterion was  conjectured by Hayman and proven by Gu.%
\begin{result} 
Let $\mathcal{F}$ be family of functions meromorphic in a planar domain $D\subset\C$, and $k$ be a positive integer.
If for each $f \in \mathcal{F}$, $f \neq 0$ and $f^{(k)} \neq 
1$, then the family $\mathcal{F}$ is normal. 
\end{result}
This was subsequently generalized by Schwick~\cite{Schwick}  and Yang~\cite{Yang} to cases where $f^{(k)}$ 
omits a fixed meromorphic 
function $h(z) \not\equiv 0$. 
Recently, Wei, Li, and Xu considered the more dynamic case where the exceptional functions vary 
with the sequence. They established the following normality criterion for a 
sequence of zero-free meromorphic functions that omit a certain sequence of meromorphic functions.

\begin{result}
Let $m$ and $k$ be positive integers such that $m\leq k$, let $\{f_n\}$ be a sequence of nowhere vanishing 
meromorphic function in a planar domain $D$, and let $\{h_n\}$ be sequence of meromorphic functions in $D$ 
such that $h_n$ converges locally uniformly with respect to the spherical metric in $D$ to a  non-vanishing 
meromorphic function $h\not\equiv \infty$ in $D$, whose poles are of multiplicity at most $m$. If for any $n$,
$\{h_n\}$ satisfy $$\overline{n}(D, f_n^{(k)} - h_n = 0) \leq k - m,$$ 
then $\{f_n\}$ is normal in $D$.
\end{result}

The object $\overline{n}(D, g = 0) $ in the statement of the above result denotes the number of zeros of the function 
$g$ in $D$, ignoring multiplicity.  
\smallskip

A careful observation of their results leaves ample scope for 
further investigations. In this regard, it is quite natural 
to raise the following questions:

\begin{itemize}

\item Is it possible to obtain the same conclusion of normality 
if the condition of omitting functions is replaced by the 
more general notion of sharing functions?

\item Can we relax the zero-free condition and allow the 
functions $f_n$ to have zeros with some suitable restrictions 
on their multiplicities?

\item Can we combine these two ideas and obtain normality 
criteria which involve both sharing of functions and the 
presence of multiple zeros?

\end{itemize}

Motivated by these questions, in the present paper, we make 
an attempt to answer the above questions and extend the 
results of Wei, Li, and Xu in these directions.

\smallskip

In order to answer the first question, we begin our 
investigation by considering the shared-function analogue 
of their results. Before proceeding further, let us recall 
the notion of sharing a function.

\smallskip

\noindent
\textit{Let $f$, $g$, and $h$ be meromorphic functions defined 
in a domain $D$. We say that $f$ and $g$ share the function 
$h$ IM (ignoring multiplicities) in $D$ if}
$$
\{z\in D:f(z)=h(z)\in\mathbb{C}\}
=
\{z\in D:g(z)=h(z)\in\mathbb{C}\},
$$
\textit{irrespective of the multiplicities of the corresponding 
zeros.}

\smallskip

It is interesting to note that, for obtaining normality, 
the full sharing condition may not be necessary. Instead, 
a suitable relation between a meromorphic function and 
its $k$-th derivative at the points where the derivative 
coincides with the target function may be sufficient.
Keeping this idea in mind, we consider the following 
more general condition:
\begin{equation}\label{eq:*}
f_n^{(k)}(z)=h_n(z)\in\mathbb{C}
\quad\Longrightarrow\quad
|h_n(z)|\leq M|f_n(z)|,
\end{equation}
where $M$ is a positive constant independent of $n$ and $z$.
\smallskip

Clearly, if $f_n$ and $f_n^{(k)}$ share $h_n$ IM, then 
the above condition is satisfied with $M=1$. On the 
other hand, if $f_n^{(k)}$ omits $h_n$, then the above 
condition is automatically satisfied for any $M>0$, 
as there are no such coincidence points.
Thus, the above condition \eqref{eq:*} is more general than both 
the omission and the sharing conditions. It enables us 
to study these two conditions under a common framework.
\smallskip

With this observation, we are now in a position to state 
our first main result. The result establishes the normality 
of a family of zero-free meromorphic functions under the 
above comparison condition, with certain suitable 
restrictions on the limiting target function.

We now state our first main result as follows:

\begin{theorem}\label{thm:main-1}
Let $k,m$ be positive integers with $1\le m\le k$, and let $D\subset\C$ be a domain. Let $\{f_n\}$ be a sequence 
of zero-free meromorphic functions in $D$, and let $\{h_n\}$ be a sequence of meromorphic functions converging 
spherically locally uniformly in $D$ to a zero-free meromorphic function $h\not\equiv\infty$, all of whose poles 
have multiplicity at most $m$. Suppose there is a constant $M>0$ such that, for every $n$ and $z*\in D$,
\begin{equation}\label{eq:hyp}
f_n^{(k)}(z*)=h_n(z*)\in\C\quad\Longrightarrow\quad |h_n(z*)|\le M|f_n(z*)|.
\end{equation}
Then $\mathcal F=\{f_n:n\in\mathbb N\}$ is normal in $D$.
\end{theorem}

It is interesting to note that the comparison condition \eqref{eq:hyp} in Theorem \ref{thm:main-1} is more general 
than the usual sharing condition. In fact, if $f_n$ and  $f_n^{(k)}$ share $h_n$ IM in $D$, then at every finite 
coincidence point of $f_n^{(k)}$ and $h_n$, we have
$$
f_n^{(k)}(z)=h_n(z)\implies f_n(z)=h_n(z).
$$
Thus, the condition \eqref{eq:hyp} is satisfied with $M=1$. As an immediate consequence of 
Theorem~\ref{thm:main-1},  we obtain the following shared-function normality criterion.

\begin{corollary} \label{cor:main-1}
Let $k$ and $m$ be positive integers with $m \leq k$. Let $\{f_n\}$ be a sequence of zero-free meromorphic functions in a 
domain $D$. Let $\{h_n\}$ be a sequence of meromorphic functions in $D$ such that $h_n \to h$ spherically locally uniformly in 
$D$, where $h\not\equiv\infty$ is a zero-free meromorphic function and all poles of 
$h$ have multiplicity at most $m$. If, for each $n$, $f_n$ and 
$f_n^{(k)}$ share $h_n$ IM, then $\{f_n\}$ is normal in $D$.
\end{corollary}

Having obtained an affirmative answer to the first question, we now turn our attention to the remaining two 
questions. It is quite natural to ask whether the zero-free condition in the above theorem can be replaced by 
some suitable  condition on the multiplicities of the zeros of the functions $f_n$.
\smallskip

It may be noted that the presence of zeros makes the  problem more difficult, as some of the arguments used 
for zero-free meromorphic functions are no longer applicable to meromorphic functions having zeros. In this 
direction, we obtain another normality criterion by allowing the functions $f_n$ to have zeros of multiplicity 
at least $k+2$. Interestingly, the comparison condition considered in our first theorem remains unchanged.
However, in this case, we consider a sequence of holomorphic target functions converging locally uniformly to a 
non-vanishing holomorphic function.
\smallskip

Our next result thus provides an affirmative answer to the remaining two questions under these assumptions. 
In particular, it brings together the notions of sharing functions and the presence of multiple zeros.
\smallskip

We state our second main result as follows:

\begin{theorem}\label{thm:hol}
Let $k$ be a positive integer and $D$ be a domain in $\C$. Let $\{f_n\}$ be a sequence of meromorphic functions 
in $D$, all of whose zeros have multiplicity at least $k+2$. Let $\{h_n\}$ be a sequence of holomorphic functions 
in $D$ converging locally uniformly to a non-vanishing holomorphic function $h$.

Suppose that there exists a constant $M>0$ such that, for every $n\in\N$ and every $z\in D$,
$$
f_n^{(k)}(z)=h_n(z)\quad\Longrightarrow\quad |h_n(z)|\leq M|f_n(z)|.
$$
Then $\mathcal F=\{f_n:n\in\mathbb N\}$ is normal in $D$.
\end{theorem}

As mentioned earlier, the comparison condition considered  in the above theorem is more general than the usual 
sharing condition. Thus, as a direct consequence of the above theorem, we obtain the following normality 
criterion for meromorphic functions having multiple zeros and sharing a sequence 
of holomorphic functions with their corresponding 
$k$-th derivatives.

\begin{corollary}\label{cor:share}
Let $k$ be a positive integer and $D$ be a domain in $\C$. Let $\{f_n\}$ be a sequence of meromorphic functions 
in $D$, all of whose zeros have multiplicity at least $k+2$, and let $\{h_n\}$ be a sequence of holomorphic 
functions converging locally uniformly in $D$ to a non-vanishing holomorphic function $h$, that is, $h(z)\ne0$ for 
all $z\in D$. If, for every $n$, $f_n$ and $f_n^{(k)}$ share $h_n$ IM in $D$, then $\{f_n\}$ is normal in $D$.
\end{corollary}

On the other hand, if $f_n^{(k)}$ omits $h_n$, then  the comparison condition in the above theorem is 
automatically satisfied. Hence, we also obtain the following normality criterion 
involving a sequence of exceptional holomorphic functions,  where the zero-free condition is replaced by a 
suitable  restriction on the multiplicities of zeros.

\begin{corollary}\label{cor:omit}
Let $k$ be a positive integer and $D$ be a domain in $\C$. Let $\{f_n\}$ be a sequence of meromorphic functions 
in $D$, all of whose zeros have multiplicity at least $k+2$, and let $\{h_n\}$ be a sequence of holomorphic 
functions converging locally uniformly in $D$ to a non-vanishing holomorphic function $h$. If, for each $n\in\N$,
$$
f_n^{(k)}(z)\ne h_n(z)\qquad\text{for all }z\in D,
$$
then $\{f_n\}$ is normal in $D$.
\end{corollary}

\section{Some Examples}

In this section, we provide some examples to show the essentiality of the hypotheses in our main theorems and 
to illustrate that some of these hypotheses cannot be omitted or further relaxed.

\begin{example}\label{ex:sharp-multiple}
The condition that all the zeros of $f_n$ have
multiplicity at least $k+2$ in
Theorem \ref{thm:hol} cannot be replaced by
the condition that all the zeros have multiplicity
at least $k+1$.
\end{example}
To see this,
take $D=\mathbb D:=\{z\in \mathbb{C}\,:\, |z|<1\}$, $a_n=1/(n+1)$, and consider
$$
f_n(z)=\frac{(z-a_n)^{k+1}}{z},
\qquad
h_n(z)=h(z)=k!.
$$
Clearly, each $f_n$ has exactly one zero in $D$,
namely $a_n$, of multiplicity $k+1$.
Differentiating $k$ times, we obtain
$$
\begin{aligned}
f_n^{(k)}(z)
=k!+\frac{(-1)^kk!(-a_n)^{k+1}}{z^{k+1}}
=k!-\frac{k!a_n^{k+1}}{z^{k+1}}.
\end{aligned}
$$
And
$$
f_n^{(k)}(z)-h_n(z)
=-\frac{k!a_n^{k+1}}{z^{k+1}},
$$
which has no zeros in $D$.
Thus,
$$
f_n^{(k)}(z)\neq h_n(z) \qquad \forall  z\in D.
$$

Hence, the comparison condition in
Theorem \ref{thm:hol} is automatically satisfied
for every $M>0$ Moreover, the sequence $\{h_n\}$ converges locally
uniformly to a non-vanishing holomorphic function.
However,
$\{f_n\}$ is not normal at the origin. 
\smallskip

This example establishes the sharpness of the
multiplicity condition $k+2$ in
Theorem \ref{thm:hol} and its omission corollary.

\begin{example}\label{ex:target-zero-omission}
The condition that the limiting function $h$ is
non-vanishing in Theorem \ref{thm:hol} cannot
be replaced merely by $h\not\equiv 0$.
\end{example}
To see this, take  $D=\mathbb D$, $a_n=1/(n+1)$, and consider
$$
f_n(z)=\frac{(z-a_n)^{k+2}}{z}
$$
and
$$
h_n(z)=(k+1)!z-(k+2)k!a_n.
$$

Clearly, each $f_n$ has exactly one zero in $D$,
namely $a_n$, of multiplicity $k+2$.
Moreover,
$$
h_n(z)\longrightarrow h(z)=(k+1)!z
$$
locally uniformly in $D$. Clearly, $h\not\equiv 0$, but $h(0)=0$.
Differentiating $f_n$, $k$ times, we obtain
$$
\begin{aligned}
f_n^{(k)}(z)
&=(k+1)!z-(k+2)k!a_n
+\frac{k!a_n^{k+2}}{z^{k+1}}.
\end{aligned}
$$
Consequently,
$$
f_n^{(k)}(z)-h_n(z)
=\frac{k!a_n^{k+2}}{z^{k+1}},
$$
which has no zeros in $D$.
Thus,
$
f_n^{(k)}(z)\neq h_n(z)
$
for every $z\in D$.
Hence, the comparison condition in
Theorem \ref{thm:hol} is automatically satisfied.
\smallskip

However,
 $\{f_n\}$ is not normal at the origin.
This example shows that the non-vanishing condition
on the limiting function $h$ is essential in
Theorem \ref{thm:hol} and its corollary~\ref{cor:omit}.

\begin{example}\label{ex:target-zero-sharing}
The conclusion of Corollary~\ref{cor:share}  may fail if the limiting
function $h$ is allowed to possess zeros.
\end{example}
Let $D=\mathbb D$ and, for $n\geq 2$, consider
$$
f_n(z)=nz^{k+2},
\qquad
h_n(z)=h(z)=z^{k+2}.
$$
Clearly, every zero of $f_n$ has multiplicity
exactly $k+2$.
Moreover, $\{h_n\}$ converges locally uniformly
to the holomorphic function $h(z)=z^{k+2}$.
Clearly, $h\not\equiv 0$, but $h(0)=0$.
Since
$$
f_n(z)-h_n(z)=(n-1)z^{k+2},
$$
the only zero of $f_n-h_n$ in $D$ is the origin.
On the other hand,
$$
f_n^{(k)}(z)=\frac{n(k+2)!}{2}z^2.
$$
Consequently,
$$
f_n^{(k)}(z)-h_n(z)
=z^2\left(\frac{n(k+2)!}{2}-z^k\right).
$$

Since $|z|<1$ and $n\geq 2$, we have
$$
|z^k|<1<\frac{n(k+2)!}{2}.
$$
Therefore, the only zero of $f_n^{(k)}-h_n$ in $D$
is also the origin.
Thus, $f_n$ and $f_n^{(k)}$ share $h_n$ IM in $D$.
However,
$\{f_n\}$ is not normal at the origin.

\section{Auxiliary Lemmas}

To prove our main results, we rely on the following established lemmas from 
Nevanlinna theory and normal family theory. In what follows, $\sconv$ denotes 
spherical locally uniform convergence.

\begin{lemma}[Zalcman--Pang lemma]\label{lem:zp}\cite[Lemma 2]{Pang-Zalcman}
Let $\mathcal F$ be a family of meromorphic functions in a domain $D$, all of whose zeros have multiplicity at 
least $l$, where $l$ is a positive integer, and suppose there is an 
$A\geq 1$ such that $|f^{(k)}(z)|\leq A$ whenever $f(z)=0, f\in\mathcal{F}$.  If $\mathcal F$ is not normal at $z_0\in D$, then, for any real $\alpha$ 
with $0\leq\alpha<l$, there exist functions $f_n\in\mathcal F$, points $z_n\to z_0$, and positive numbers $
\rho_n\to0$ such that
$$
g_n(\zeta)=\rho_n^{-\alpha}f_n(z_n+\rho_n\zeta)\sconv g(\zeta)
$$
locally uniformly in $\C$, where $g$ is a nonconstant meromorphic function in $\C$, all of whose zeros have 
multiplicity at least $l$. Moreover, $g$ has bounded spherical derivative and
is of order at most two.
\end{lemma}

\begin{lemma}\cite[Theorem 1]{Yang14}\label{lem:yang-liu}
Let $k$ be a positive integer, let $g$ be a transcendental
meromorphic function in $\mathbb C$, and let
$R\not\equiv 0$ be a rational function. If all but finitely many zeros of $g$ have multiplicity
at least $k+1$, then $g^{(k)}-R$ has infinitely many
zeros in $\mathbb C$.
\end{lemma}



\begin{lemma}\label{lem:rational}
Let $k$ be a positive integer and let $g$ be a nonconstant zero-free rational function. Let $P$ be a nonzero 
polynomial with $\deg P=p$, where $0\leq p\leq k$. Then $g^{(k)}-1/P$ has at least $k+1-p$ zeros in
$\mathbb C$, counting multiplicities.
\end{lemma}

\begin{proof}
For $1\leq p\leq k$, the conclusion follows immediately from Lemma 3 of Wei, Li, and Xu \cite{Wei}.
Thus, it remains to consider the case $p=0$.
\smallskip

Let $P(z)\equiv a\neq 0$. Since $g$ is a nonconstant
zero-free rational function, we can write
$
g(z)={c}/{Q(z)},
$
where $c\neq 0$ and $Q$ is a nonconstant polynomial.
Let $b_1,b_2,\ldots,b_t$ be the distinct poles of $g$
with respective multiplicities $q_1,q_2,\ldots,q_t$.
Set
$
F(z):=g^{(k)}(z)-{1}/{a}.
$
Clearly, each $b_j$ is a pole of $F$ of multiplicity
$q_j+k$. Moreover, since
$
g^{(k)}(z)\to 0\quad\text{as }z\to\infty,
$
we have
$
\displaystyle F(z)\to-{1}/{a}\neq 0
\quad\text{as }z\to\infty.
$
Thus, infinity is neither a zero nor a pole of $F$.
\smallskip

Since the total multiplicity of the zeros of a
nonconstant rational function is equal to the total
multiplicity of its poles on the extended complex plane,
it follows that $F$ has
$
\sum_{j=1}^{t}(q_j+k)\geq k+1
$
zeros in $\mathbb C$, counting multiplicities.
This proves the lemma.
\end{proof}

\begin{lemma}\label{lem:value-distribution}
Let $k$ be a positive integer and let $g$ be a nonconstant
zero-free meromorphic function in $\mathbb C$.
Let $P$ be a nonzero polynomial with $\deg P\leq k$.
Then
$$
g^{(k)}-\frac{1}{P}\not\equiv 0
$$
and $g^{(k)}-1/P$ has at least one zero in $\mathbb C$.
Moreover, every zero of $g^{(k)}-1/P$ is a point at
which both $g$ and $1/P$ are finite.
\end{lemma}

\begin{proof}
First, suppose that $g$ is transcendental meromorphic.
Since $g$ is zero-free, the hypotheses of
Lemma \ref{lem:yang-liu} are automatically satisfied.
Applying Lemma \ref{lem:yang-liu} with
$
R(z)={1}/{P(z)},
$
we conclude that $g^{(k)}-1/P$ has infinitely many zeros.
\smallskip

Next, suppose that $g$ is rational. By
Lemma \ref{lem:rational}, the function $g^{(k)}-1/P$
has at least one zero in $\mathbb C$.
We now show that
$
g^{(k)}-{1}/{P}\not\equiv 0.
$
Suppose, on the contrary, that
$
g^{(k)}\equiv{1}/{P}.
$
If $g$ has a pole of multiplicity $q\geq 1$, then
$g^{(k)}$ has a pole of multiplicity $q+k\geq k+1$.
However, every pole of $1/P$ has multiplicity at
most $k$. This is a contradiction.
Thus, $g$ must be entire.%
\smallskip

If $P$ is nonconstant, then $1/P$ has at least one
pole in $\mathbb C$, whereas $g^{(k)}$ is entire.
This is again a contradiction.
\smallskip

If $P$ is constant, then $g^{(k)}$ is a nonzero
constant. Consequently, $g$ is a polynomial of degree
exactly $k$. Since $k\geq 1$, this contradicts the
zero-freeness of $g$.
Hence,
$
g^{(k)}-{1}/{P}\not\equiv 0.
$
Finally, at any pole of $g$, the pole of $g^{(k)}$
cannot be cancelled by a pole of $1/P$, because their
pole multiplicities are different.
Also, if $1/P$ has a pole at a point which is not a
pole of $g$, then $g^{(k)}-1/P$ has a pole at that
point.
Therefore, every zero of $g^{(k)}-1/P$ is a point
at which both $g$ and $1/P$ are finite.
This completes the proof.
\end{proof}

\begin{lemma}\cite[Lemma 10]{WangFang}\label{lem:WangFang}
\ Let $f(z)$ be a meromorphic function of finite order in the plane, and let $k$ be a positive integer. 
If all zeros of $f(z)$ have multiplicity at least $k+2$ and
$
f^{(k)}(z)\ne 1,
$
then $f(z)$ is a constant.
\end{lemma}

\begin{lemma}\label{lem:multiple-zero-value}
Let $k$ be a positive integer and let $g$ be a nonconstant
meromorphic function of finite order in $\mathbb C$,
all of whose zeros have multiplicity at least $k+2$.
Then, for every $a\in\mathbb C\setminus\{0\}$,
$
g^{(k)}-a\not\equiv 0,
$
and $g^{(k)}-a$ has at least one zero in $\mathbb C$.
\end{lemma}

\begin{proof}
Suppose that $g^{(k)}\equiv a$. Then $g$ must be a
polynomial of degree exactly $k$, which contradicts
the fact that all the zeros of $g$ have multiplicity
at least $k+2$.
Thus, $g^{(k)}-a\not\equiv 0$.
If $g^{(k)}-a$ has no zeros in $\mathbb C$, then
the function
$
G(z)={g(z)}/{a}
$
is a nonconstant meromorphic function of finite order,
all of whose zeros have multiplicity at least $k+2$,
and satisfies
$
G^{(k)}(z)\neq 1
$
for every $z\in\mathbb C$.
By Lemma~\ref{lem:WangFang}, $G$ must be
constant, which is a contradiction.
Hence, $g^{(k)}-a$ has at least one zero in $\mathbb C$.
\end{proof}

\begin{lemma}\label{lem:extension}
Let $\{u_n\}$ be a sequence of zero-free meromorphic functions in a disk $\Delta=D(0,r)$.
Suppose that
$
u_n\xrightarrow{\chi}u
$
locally uniformly in $\Delta'=\Delta\setminus\{0\}$, where $u\not\equiv 0$. Then the convergence extends 
spherically locally uniformly throughout $\Delta$.
\end{lemma}

\begin{proof}
Since each $u_n$ is zero-free, the function
$
v_n:={1}/{u_n}
$
is holomorphic in $\Delta$. As $u_n\xrightarrow{\chi}u$, either $u\equiv\infty$ or
$u$ is meromorphic in $\Delta'$. In the latter case, since $u\not\equiv 0$, it follows
from Hurwitz's theorem that $u$ is zero-free.
Therefore,
$
v_n\xrightarrow{\chi}{1}/{u}
$
locally uniformly in $\Delta'$, where $1/u\equiv 0$
if $u\equiv\infty$.
\smallskip

In either case, $1/u$ is holomorphic in $\Delta'$.
Consequently, the above convergence is 
locally uniform convergence in $\Delta'$ with respect to the euclidean metric, we shall call it 
ordinary locally uniform convergence in $\Delta'$.
Choose any $R$ with $0<R<r$. Since $\{v_n\}$ converges
uniformly on the circle $|z|=R$, we have, as $n,j\to\infty$,
$$
\max_{|z|=R}|v_n(z)-v_j(z)|\longrightarrow 0.
$$
By the maximum modulus principle,
$$
\max_{|z|\leq R}|v_n(z)-v_j(z)|
\leq
\max_{|z|=R}|v_n(z)-v_j(z)|
\longrightarrow 0.
$$
Thus, $\{v_n\}$ is uniformly Cauchy on every compact
subset of $\Delta$. It follows that there exists a
holomorphic function $v$ in $\Delta$ such that
$
v_n\longrightarrow v
$
locally uniformly in $\Delta$. Consequently,
$
u_n\xrightarrow{\chi}{1}/{v}
$
locally uniformly in $\Delta$, with the convention
that $1/v\equiv\infty$ if $v\equiv 0$. This proves the required assertion.
\end{proof}

\begin{lemma}\label{lem:constant-limit}
Let $k$ be a positive integer and let $P$ be a nonzero
polynomial with $\deg P\leq k$.
Let $\{G_n\}$ be a sequence of zero-free meromorphic
functions and let $\{H_n\}$ be a sequence of meromorphic
functions, both defined on disks centred at the origin
whose radii tend to infinity. Suppose that
$$
G_n\xrightarrow{\chi}G
\quad\text{and}\quad
H_n\xrightarrow{\chi}{1}/{P}
$$
locally uniformly in $\mathbb C$.
 Further, suppose that there exists a sequence of
non-negative real numbers $\varepsilon_n\to 0$ such that
$$
G_n^{(k)}(\zeta)=H_n(\zeta)\in\mathbb C
\quad\Longrightarrow\quad
|H_n(\zeta)|\leq
\varepsilon_n|G_n(\zeta)|.
$$
Then $G$ is constant, possibly identically infinity.
\end{lemma}

\begin{proof}
Suppose, on the contrary, that $G$ is nonconstant.
Since each $G_n$ is zero-free, it follows from
Hurwitz's theorem that $G$ is a zero-free meromorphic
function in $\mathbb C$.
By Lemma \ref{lem:value-distribution},
$
G^{(k)}-({1}/{P})\not\equiv 0
$
and there exists a point $\zeta_0\in\mathbb C$
such that
$
G^{(k)}(\zeta_0)={1}/{P(\zeta_0)}.
$
Moreover, $G(\zeta_0)\neq\infty$ and $P(\zeta_0)\neq 0$.
Choose a sufficiently small neighbourhood of $\zeta_0$
in which both $G$ and $1/P$ are holomorphic.
\smallskip

Since spherical convergence to a finite holomorphic
function implies  locally uniform convergence in the euclidean metric,
the functions $G_n$ and $H_n$ are holomorphic in a
smaller neighbourhood of $\zeta_0$ for all sufficiently
large $n$, and
$
G_n^{(k)}-H_n
\longrightarrow
G^{(k)}-({1}/{P})
$
locally uniformly there.
Hence, by Hurwitz's theorem, there exist points
$\zeta_n\to\zeta_0$ such that
$
G_n^{(k)}(\zeta_n)=H_n(\zeta_n)\in\mathbb C
$
for all sufficiently large $n$.
\smallskip

By hypothesis,
$
|H_n(\zeta_n)|
\leq\varepsilon_n|G_n(\zeta_n)|.
$
Since $\zeta_n\to\zeta_0$, we have
$
H_n(\zeta_n)\longrightarrow{1}/{P(\zeta_0)}
$
and
$
G_n(\zeta_n)\longrightarrow G(\zeta_0)\in\mathbb C.
$
Letting $n\to\infty$ in the above inequality and
using $\varepsilon_n\to 0$, we obtain
$
0<
\left|{1}/{P(\zeta_0)}\right|
\leq 0,
$
which is a contradiction.
Therefore, $G$ must be constant.
\end{proof}

\section{Proof of Main Theorems}
\begin{proof}[Proof of Theorem~\ref{thm:main-1}]
Since normality is a local property, it is sufficient
to show that $\mathcal F=\{f_n:n\in\mathbb N\}$ is
normal at an arbitrary point $z_0\in D$. Without loss of generality, we may assume that $z_0=0$.
We first make a simple observation concerning the
hypothesis \eqref{eq:hyp}, which will be used repeatedly
in the proof.
\smallskip

 Let $a_n\neq 0$, $t_n\in\mathbb C$, and let $p$ be an
integer with $0\leq p\leq k$. Define
$$
G_n(\zeta)=a_n^{p-k}f_n(t_n+a_n\zeta)
$$
and
$$
H_n(\zeta)=a_n^ph_n(t_n+a_n\zeta).
$$
Differentiating $G_n$ $k$ times, we obtain
$$
G_n^{(k)}(\zeta)
=a_n^pf_n^{(k)}(t_n+a_n\zeta).
$$
Thus, if
$$
G_n^{(k)}(\zeta)=H_n(\zeta)\in\mathbb C,
$$
then
$$
f_n^{(k)}(t_n+a_n\zeta)
=h_n(t_n+a_n\zeta)\in\mathbb C.
$$
By hypothesis \eqref{eq:hyp}, it follows that
$$
\begin{aligned}
|H_n(\zeta)|
&=|a_n|^p|h_n(t_n+a_n\zeta)|\\
&\leq M|a_n|^p|f_n(t_n+a_n\zeta)|\\
&=M|a_n|^k|G_n(\zeta)|.
\end{aligned}
$$
Consequently, the rescaled functions satisfy
$$
G_n^{(k)}(\zeta)=H_n(\zeta)\in\mathbb C
\quad\Longrightarrow\quad
|H_n(\zeta)|\leq M|a_n|^k|G_n(\zeta)|.
$$

We now distinguish the following two cases.
\smallskip

\noindent
\textit{Case 1. The origin is not a pole of $h$.}

In this case, $h$ is holomorphic in a neighbourhood
of the origin. Moreover, since $h$ is zero-free,
we have
$
h(0)\neq 0.
$
Suppose, on the contrary, that $\mathcal F$ is not
normal at the origin. By Lemma \ref{lem:zp}, with $\alpha=k$, there
exist a subsequence of $\{f_n\}$, which we continue
to denote by $\{f_n\}$, a sequence of points $z_n\to 0$,
and a sequence of positive real numbers $\rho_n\to 0$
such that
$$
g_n(\zeta)=\rho_n^{-k}f_n(z_n+\rho_n\zeta)
\xrightarrow{\chi}g(\zeta)
$$
locally uniformly in $\mathbb C$, where $g$ is a
nonconstant zero-free meromorphic function in
$\mathbb C$.
\smallskip


Differentiating $g_n$ $k$ times, we obtain
$$
g_n^{(k)}(\zeta)
=f_n^{(k)}(z_n+\rho_n\zeta).
$$
Set
$$
H_n(\zeta)=h_n(z_n+\rho_n\zeta).
$$
Since $h_n$ converges spherically locally uniformly
to $h$ in $D$, and $h$ is holomorphic near the origin,
the convergence is  locally uniform in a
sufficiently small neighbourhood of the origin.
Hence,
$
H_n(\zeta)\rightarrow h(0)
$
locally uniformly in $\mathbb C$.
\smallskip

By the observation made at the beginning of the
proof, with $a_n=\rho_n$, $t_n=z_n$ and $p=0$,
we have
$$
g_n^{(k)}(\zeta)=H_n(\zeta)\in\mathbb C
\quad\Longrightarrow\quad
|H_n(\zeta)|\leq M\rho_n^k|g_n(\zeta)|.
$$
Since $\rho_n\to 0$, we have
$
M\rho_n^k\longrightarrow 0.
$
Applying Lemma \ref{lem:constant-limit} with
$
P(\zeta)={1}/{h(0)},
$
we conclude that $g$ is constant. This is a  contradiction as $g$ is nonconstant.
Hence, $\mathcal F$ is normal at every point of $D$
at which $h$ is holomorphic.

\medskip

\noindent
\textit{Case 2. The origin is a pole of $h$.}

Suppose that the origin is a pole of $h$ of
multiplicity $p$, where $1\leq p\leq m\leq k$.
Choose a sufficiently small disk
$\Delta=\Delta(0,r)$ such that its closure is
contained in $D$ and $h$ has no poles in
$\Delta'=\Delta\setminus\{0\}$.
We may write
$
h(z)={b(z)}/{z^p},
$
where $b$ is holomorphic and zero-free in $\Delta$,
and $b(0)\neq 0$. By Case 1, $\mathcal F$ is normal in $\Delta'$.
We shall prove normality at the origin by induction
on the multiplicity $p$ of the pole. \smallskip

The case $p=0$, corresponding to a holomorphic
limiting target, has already been established
in Case 1.
Assume that the required result holds whenever
all the poles of the limiting target function have
multiplicity at most $p-1$.
We shall prove the result when the limiting target
has a pole of multiplicity $p$ at the origin.
Suppose, on the contrary, that $\mathcal F$ is
not normal at the origin.

\smallskip

\noindent \textit{Step 1. Selection of a nonnormal subsequence.}
By Marty's criterion, there exist a subsequence of
$\{f_n\}$, still denoted by $\{f_n\}$, and a sequence
of points $w_n\to 0$ such that
$
f_n^{\#}(w_n)\longrightarrow\infty,
$
Thus, no further subsequence of $\{f_n\}$ can
converge spherically locally uniformly in any
neighbourhood of the origin.
\smallskip

Since $\mathcal F$ is normal in $\Delta'$, after
passing to a further subsequence, we may assume that
$
f_n\xrightarrow{\chi}f
$
locally uniformly in $\Delta'$.
We {\bf claim} that $f\equiv 0$. Indeed, if $f\not\equiv 0$, then, by
Lemma \ref{lem:extension}, the convergence of
$\{f_n\}$ extends spherically locally uniformly
throughout $\Delta$.
This contradicts the fact that
$
f_n^{\#}(w_n)\longrightarrow\infty.
$
Therefore, $f\equiv 0$. Consequently,
$
f_n\longrightarrow 0
$
ordinarily locally uniformly in $\Delta'$.


\smallskip

\noindent
\textit{Step 2. Factorization of the functions $h_n$.}
Since $h$ is zero-free, the function
$$
\frac{1}{h(z)}=\frac{z^p}{b(z)}
$$
is holomorphic in $\Delta$ and has a zero of
multiplicity exactly $p$ at the origin. By the spherical locally uniform convergence
of $h_n$ to $h$, we have
$$
\frac{1}{h_n}\xrightarrow{\chi}\frac{1}{h}
$$
locally uniformly in $\Delta$.
Since $1/h$ is holomorphic in $\Delta$, after
shrinking the disk and discarding finitely many
terms, we may assume that $1/h_n$ is holomorphic
there and
$$
\frac{1}{h_n}\longrightarrow\frac{1}{h}
$$ ordinarily locally uniformly. In particular, the functions $h_n$ are zero-free
in this smaller disk. By Rouche's theorem, for all sufficiently large $n$,
the function $1/h_n$ has exactly $p$ zeros in a
sufficiently small fixed disk about the origin,
counting multiplicities. Since $1/h$ has no zeros other than the origin
in this disk, all these zeros of $1/h_n$ tend to
the origin.
Equivalently, $h_n$ has exactly $p$ poles, counting
multiplicities, in this disk, and all these poles
tend to the origin.
\smallskip

After passing to a subsequence, we may assume that
the number of distinct poles and their respective
multiplicities are independent of $n$.
Let
$
z_{n,1},z_{n,2},\ldots,z_{n,s}
$
be the distinct poles of $h_n$, with respective
multiplicities $p_1,p_2,\ldots,p_s$, where
$
p_1+p_2+\cdots+p_s=p
$
and
$
z_{n,j}\longrightarrow 0,
\ j=1,2,\ldots,s.
$
Thus, we may express $h_n$ in the form
$$
h_n(z)=
\frac{b_n(z)}
{\displaystyle\prod_{j=1}^{s}
(z-z_{n,j})^{p_j}},
$$
where $b_n$ is holomorphic and zero-free in a
fixed neighbourhood of the origin.
\smallskip

We next show that
$
b_n\longrightarrow b
$
locally uniformly in that neighbourhood.
Indeed, on any sufficiently small fixed circle
$|z|=R$ surrounding the origin, we have
$
h_n(z)\longrightarrow h(z)={b(z)}/{z^p}
$ uniformly. Also,
$
\prod_{j=1}^{s}(z-z_{n,j})^{p_j}
\longrightarrow z^p
$
uniformly on that circle.
Consequently,
$$
b_n(z)
=
h_n(z)\prod_{j=1}^{s}(z-z_{n,j})^{p_j}
\longrightarrow b(z)
$$
uniformly on the circle $|z|=R$.

Since $b_n-b$ is holomorphic inside and on this
circle, the maximum modulus principle gives
$$
\max_{|z|\leq R}|b_n(z)-b(z)|
\leq
\max_{|z|=R}|b_n(z)-b(z)|
\longrightarrow 0.
$$
Hence, the required locally uniform convergence
$b_n\to b$ follows.
By replacing $f_n(z)$ and $h_n(z)$ by
$f_n(z+z_{n,1})$ and $h_n(z+z_{n,1})$, respectively,
we may assume that
$
z_{n,1}=0.
$
These translated functions are defined on a common
smaller disk about the origin for all sufficiently
large $n$. Since $z_{n,1}\to 0$, this translation preserves
the convergence of the target functions, the
comparison condition, and the locally uniform
convergence of $f_n$ to zero on the punctured disk.
Moreover, the translated spherical derivatives
at $w_n-z_{n,1}\to 0$ still tend to infinity.
Hence, the nonnormality of the selected sequence
at the origin is also preserved.
\smallskip

For simplicity, we continue to use the same
notation for the translated functions.
We now distinguish two possibilities, according
as $s=1$ or $s\geq 2$.

\medskip
\noindent
\textit{Case 2.1. $s=1$.}
In this case, $h_n$ has precisely one pole near
the origin, of multiplicity $p$.
After the translation made above, we have
$
h_n(z)={b_n(z)}/{z^p},
$
where $b_n\to b$ locally uniformly and $b(0)\neq 0$.
Suppose that $\{f_n\}$ is not normal at the origin.
Applying Lemma \ref{lem:zp} with
$\alpha=k-p\geq 0$, we obtain a subsequence
of $\{f_n\}$, still denoted by $\{f_n\}$,
a sequence of points $\xi_n\to 0$, and a
sequence of positive real numbers $\rho_n\to 0$
such that
$$
g_n(\zeta)=\rho_n^{p-k}
f_n(\xi_n+\rho_n\zeta)
\xrightarrow{\chi}g(\zeta)
$$
locally uniformly in $\mathbb C$, where $g$ is
a nonconstant zero-free meromorphic function
in $\mathbb C$.
\smallskip
Define
$$
H_n(\zeta)=\rho_n^ph_n(\xi_n+\rho_n\zeta).
$$
Using the representation of $h_n$, we obtain
$$
H_n(\zeta)
=
\frac{b_n(\xi_n+\rho_n\zeta)}
{\left(\zeta+\dfrac{\xi_n}{\rho_n}\right)^p}.
$$
Moreover,
$
g_n^{(k)}(\zeta)
=\rho_n^pf_n^{(k)}(\xi_n+\rho_n\zeta).
$
Therefore, by the observation at the beginning
of the proof,
$$
g_n^{(k)}(\zeta)=H_n(\zeta)\in\mathbb C
\quad\Longrightarrow\quad
|H_n(\zeta)|\leq M\rho_n^k|g_n(\zeta)|.
$$
Passing to a further subsequence, if necessary,
we may assume that either $\xi_n/\rho_n$ converges
to a finite complex number or
$|\xi_n/\rho_n|\to\infty$.

\smallskip

\noindent
\textit{Case 2.1.1. $\xi_n/\rho_n\to\alpha\in\mathbb C$.}
 Since $\xi_n\to 0$, $\rho_n\to 0$ and $b_n\to b$,
we have
$
b_n(\xi_n+\rho_n\zeta)\longrightarrow b(0)
$
locally uniformly in $\mathbb C$.
Consequently,
$$
H_n(\zeta)\xrightarrow{\chi}
\frac{b(0)}{(\zeta+\alpha)^p}
$$
locally uniformly in $\mathbb C$.
The spherical convergence at the pole
$\zeta=-\alpha$ follows by considering the
reciprocals, since $b(0)\neq 0$.
Setting
$$
P(\zeta)=\frac{(\zeta+\alpha)^p}{b(0)},
$$
we see that $P$ is a nonzero polynomial with
$\deg P=p\leq k$.
Since
$
M\rho_n^k\longrightarrow 0,
$
all the hypotheses of Lemma \ref{lem:constant-limit}
are satisfied by $g_n$ and $H_n$. It follows that $g$ is constant, which is a contradiction as
$g$ is nonconstant.

\medskip
\noindent
\textit{Case 2.1.2. $|\xi_n/\rho_n|\to\infty$.}
In this case, $\xi_n\neq 0$ for all sufficiently
large $n$.
Define
\begin{center}
$
L_n(\zeta)=\xi_n^{p-k}
f_n(\xi_n+\xi_n\zeta)
$ \ 
and \
$
B_n(\zeta)=\xi_n^p
h_n(\xi_n+\xi_n\zeta).
$
\end{center}
Then
$$
B_n(\zeta)
=
\frac{b_n(\xi_n+\xi_n\zeta)}{(1+\zeta)^p}.
$$
Since $\xi_n\to 0$ and $b_n\to b$, we have
$
B_n(\zeta)\longrightarrow
{b(0)}/{(1+\zeta)^p}
$
ordinarily locally uniformly in the unit disk
$\Delta(0,1)$.
Clearly, the limiting function is holomorphic
and zero-free in $\Delta(0,1)$.
Also, by the observation at the beginning of
the proof,
$$
L_n^{(k)}(\zeta)=B_n(\zeta)\in\mathbb C
\quad\Longrightarrow\quad
|B_n(\zeta)|\leq M|\xi_n|^k|L_n(\zeta)|.
$$
Since $\xi_n\to 0$, the constants $M|\xi_n|^k$
are uniformly bounded.
Thus, by Case 1, the sequence $\{L_n\}$ is
normal in $\Delta(0,1)$.
After passing to a subsequence, we may assume that
$
L_n\xrightarrow{\chi}L
$
locally uniformly in $\Delta(0,1)$.
From the definitions of $L_n$ and $g_n$, we obtain
$$
\begin{aligned}
g_n(\zeta)
&=\rho_n^{p-k}
f_n(\xi_n+\rho_n\zeta)\\
&=\left(\frac{\xi_n}{\rho_n}\right)^{k-p}
L_n\left(\frac{\rho_n}{\xi_n}\zeta\right).
\end{aligned}
$$
Since
$
{\rho_n}/{\xi_n}\longrightarrow 0,
$
we distinguish the following two possibilities.
\smallskip

If $L(0)=\infty$, then
$$
L_n\left(\frac{\rho_n}{\xi_n}\zeta\right)
\xrightarrow{\chi}\infty
$$
locally uniformly in $\mathbb C$.
Since $k-p\geq 0$ and
$|\xi_n/\rho_n|\to\infty$, it follows that
$$
g_n(\zeta)\xrightarrow{\chi}\infty
$$
locally uniformly in $\mathbb C$.
Consequently, $g\equiv\infty$, which contradicts
the nonconstancy of $g$.
\smallskip

Now suppose that $L(0)\neq\infty$.
In this case, $L$ is holomorphic in a sufficiently
small neighbourhood of the origin, and
$
L_n\longrightarrow L
$
ordinarily locally uniformly there.
Consequently, for every non-negative integer $j$,
we have
$
L_n^{(j)}\longrightarrow L^{(j)}
$
locally uniformly in a smaller neighbourhood
of the origin.
Let $d=k-p\geq 0$.
From
$$
g_n(\zeta)
=
\left(\frac{\xi_n}{\rho_n}\right)^d
L_n\left(\frac{\rho_n}{\xi_n}\zeta\right),
$$
by differentiating $d$ times, we obtain
$$
g_n^{(d)}(\zeta)
=
L_n^{(d)}
\left(\frac{\rho_n}{\xi_n}\zeta\right).
$$
Since $\rho_n/\xi_n\to 0$, the functions $g_n$
are eventually holomorphic on every fixed compact
subset of $\mathbb C$.
A spherical locally uniform limit of holomorphic
functions is either holomorphic or identically
infinity. Since $g$ is nonconstant, it follows
that $g$ is entire.
Hence, the convergence $g_n\to g$ is ordinary
locally uniform in $\mathbb C$.

Passing to the limit in the preceding derivative
identity, we obtain
$
g^{(d)}(\zeta)=L^{(d)}(0)
$
for every $\zeta\in\mathbb C$.
\begin{itemize}
\item 
If $d=0$, then $g$ is constant, which is a
contradiction.

\item If $d\geq 1$, then $g$ is a polynomial of degree
at most $d=k-p$.
 However, since $g$ is zero-free, the fundamental
theorem of algebra implies that $g$ must be constant.
This again contradicts the nonconstancy of $g$.
\end{itemize}
Thus, in both Cases 2.1.1 and 2.1.2, we arrive at
a contradiction.
This completes the proof of Case 2.1.

\medskip
\noindent
\textit{Case 2.2. $s\geq 2$.}
Recall that
$$
h_n(z)=
\frac{b_n(z)}
{\displaystyle\prod_{j=1}^{s}(z-z_{n,j})^{p_j}},
$$
where $b_n\to b$ locally uniformly, $b(0)\neq 0$,
$
z_{n,1}=0
\quad\text{and}\quad
\sum_{j=1}^{s}p_j=p.
$
After rearranging the poles and passing to a
subsequence, if necessary, we may assume that
$$
0=|z_{n,1}|
\leq |z_{n,2}|
\leq\cdots\leq |z_{n,s}|.
$$
Set
$$
c_n=z_{n,s}.
$$
Since $s\geq 2$, the poles $z_{n,1}$ and $z_{n,s}$
are distinct. Therefore, $c_n\neq 0$.
Moreover, $c_n\to 0$.
Define
\begin{center}
$
F_n(\zeta)=c_n^{p-k}f_n(c_n\zeta)
$ \
and \
$
A_n(\zeta)=c_n^ph_n(c_n\zeta).
$
\end{center}
It follows that
$$
A_n(\zeta)=
\frac{b_n(c_n\zeta)}
{\displaystyle\prod_{j=1}^{s}
\left(\zeta-\frac{z_{n,j}}{c_n}\right)^{p_j}}.
$$
Since
$
\left|{z_{n,j}}/{c_n}\right|\leq 1,
\ j=1,2,\ldots,s,
$
after passing to a subsequence, we may assume that
$
{z_{n,j}}/{c_n}\longrightarrow\alpha_j, \
 j=1,2,\ldots,s,
$
where $\alpha_1=0$ and $\alpha_s=1$.
Also,
$
b_n(c_n\zeta)\longrightarrow b(0)
$
locally uniformly in $\mathbb C$.
Consequently,
$
A_n\xrightarrow{\chi}A
$
locally uniformly in $\mathbb C$, where
$$
A(\zeta)=
\frac{b(0)}
{\displaystyle\prod_{j=1}^{s}
(\zeta-\alpha_j)^{p_j}}.
$$
The convergence follows throughout $\mathbb C$,
including at the poles of $A$, by considering
the reciprocals $1/A_n$ and using $b(0)\neq 0$.
Clearly, $A$ is a zero-free meromorphic function
having at least two distinct poles, namely
$\zeta=0$ and $\zeta=1$.
Even though some of the numbers $\alpha_j$ may
coincide, the total multiplicity of the poles
of $A$ is $p$.
Since $A$ has at least two distinct poles, the
multiplicity of each pole of $A$ is strictly less
than $p$.
Furthermore, by the observation made at the
beginning of the proof,
$$
F_n^{(k)}(\zeta)=A_n(\zeta)\in\mathbb C
\quad\Longrightarrow\quad
|A_n(\zeta)|\leq M|c_n|^k|F_n(\zeta)|.
$$
Since $c_n\to 0$, the comparison constants
$M|c_n|^k$ are uniformly bounded.
Therefore, by the induction hypothesis,
$\{F_n\}$ is normal on every fixed disk on which
the functions are defined for all sufficiently
large $n$.
Since $c_n\to 0$, the domains of definition
of the rescaled functions contain disks whose
radii tend to infinity.
Using a diagonal subsequence argument, we may
assume that
$
F_n\xrightarrow{\chi}F
$
locally uniformly in $\mathbb C$.
Set
$$
P(\zeta)=\frac{1}{b(0)}
\prod_{j=1}^{s}(\zeta-\alpha_j)^{p_j}.
$$
Then $P$ is a nonzero polynomial of degree
$p\leq k$, and
$
A(\zeta)={1}/{P(\zeta)}.
$
Since
$
M|c_n|^k\longrightarrow 0,
$
Lemma~\ref{lem:constant-limit} implies that
$F$ is constant. 
\smallskip

Before considering the two possibilities for
this constant, we establish the following claim.

\medskip
\noindent
\textit{Claim.}
There cannot exist a sequence of nonzero complex
numbers $d_n\to 0$ such that
\begin{center}
$
\left|\frac{c_n}{d_n}\right|=O(1)
$\
and \
$
d_n^{p-k}f_n(d_n\zeta)
\xrightarrow{\chi}C
$\end{center}
locally uniformly in $\mathbb C$, where
$C\in\mathbb C$ is a finite constant.

\medskip
\noindent
\textit{Proof of the claim.}
Suppose, on the contrary, that such a sequence
$\{d_n\}$ exists.
Set
$$
J_n(\zeta)=d_n^{p-k}f_n(d_n\zeta).
$$
By assumption,
$
J_n\xrightarrow{\chi}C
$
locally uniformly in $\mathbb C$.
Since $C$ is finite, this convergence is ordinary
locally uniform, and $J_n$ is eventually
holomorphic on every fixed compact subset of
$\mathbb C$.
We first show that there must exist, after
passing to a subsequence, poles $a_n$ of $f_n$
such that $a_n\to 0$.
Indeed, if no such subsequence exists, then
there is a fixed neighbourhood of the origin
in which $f_n$ is holomorphic for all sufficiently
large $n$.
Recall that
$
f_n\longrightarrow 0
$
locally uniformly on the punctured disk.
Hence, on the boundary of a sufficiently small
fixed disk centred at the origin, $f_n$ converges
uniformly to zero.
By the maximum modulus principle, the convergence
extends uniformly throughout that disk.
This contradicts the choice of the nonnormal
subsequence.
Thus, after extraction, there exist poles
$a_n\to 0$ of $f_n$.

We {\it claim} that
$
\left|{a_n}/{d_n}\right|\longrightarrow\infty.
$
Otherwise, along a further subsequence, the
points $a_n/d_n$ would remain in a fixed compact
subset of $\mathbb C$.
Since $a_n$ is a pole of $f_n$, the point
$a_n/d_n$ would be a pole of $J_n$.
This contradicts the locally uniform spherical
convergence of $J_n$ to the finite constant $C$.
Consequently,
$
{d_n}/{a_n}\longrightarrow 0.
$
In particular, $a_n\neq 0$ for all sufficiently
large $n$.
Define
\begin{center}
$
U_n(\zeta)=a_n^{p-k}f_n(a_n\zeta)
$ \
and \
$
V_n(\zeta)=a_n^ph_n(a_n\zeta).
$\end{center}
Then
$$
V_n(\zeta)=
\frac{b_n(a_n\zeta)}
{\displaystyle\prod_{j=1}^{s}
\left(\zeta-\frac{z_{n,j}}{a_n}\right)^{p_j}}.
$$

Now, since $|z_{n,j}|\leq |c_n|$ for every $j$
and $c_n/d_n$ is bounded, we obtain
$$
\begin{aligned}
\left|\frac{z_{n,j}}{a_n}\right|
&\leq \left|\frac{c_n}{a_n}\right|\\
&=\left|\frac{c_n}{d_n}\right|
\left|\frac{d_n}{a_n}\right|
\longrightarrow 0.
\end{aligned}
$$
Therefore,
$$
V_n(\zeta)\xrightarrow{\chi}
\frac{b(0)}{\zeta^p}
$$
locally uniformly in $\mathbb C$.

By the observation made at the beginning of
the proof,
$$
U_n^{(k)}(\zeta)=V_n(\zeta)\in\mathbb C
\quad\Longrightarrow\quad
|V_n(\zeta)|\leq M|a_n|^k|U_n(\zeta)|.
$$
Since $a_n\to 0$, the constants $M|a_n|^k$
are uniformly bounded.
Moreover, the limiting target $b(0)/\zeta^p$
is holomorphic and zero-free in
$\mathbb C\setminus\{0\}$.
Hence, by Case 1, the sequence $\{U_n\}$ is
normal in $\mathbb C\setminus\{0\}$, in the
sense that its tails are normal on every
relatively compact subdomain.
After passing to a subsequence and using a
diagonal argument, we may assume that
$
U_n\xrightarrow{\chi}U
$
locally uniformly in $\mathbb C\setminus\{0\}$.
Since $a_n$ is a pole of $f_n$, we have
$
U_n(1)=\infty.
$
Consequently,
$
U(1)=\infty.
$
In particular, $U\not\equiv 0$.
\smallskip

Since each $U_n$ is zero-free, it follows
from Lemma \ref{lem:extension}, applied
on a sufficiently small fixed disk centred
at the origin, that the convergence extends
across the origin.
Thus,
$
U_n\xrightarrow{\chi}U
$
locally uniformly throughout $\mathbb C$.
On the other hand, using the definitions
of $U_n$ and $J_n$, we obtain
$$
\begin{aligned}
U_n(0)
&=a_n^{p-k}f_n(0)\\
&=\left(\frac{d_n}{a_n}\right)^{k-p}
d_n^{p-k}f_n(0)\\
&=\left(\frac{d_n}{a_n}\right)^{k-p}J_n(0).
\end{aligned}
$$
Since $J_n(0)\to C$ and $d_n/a_n\to 0$, it follows
that
$$
U(0)=
\begin{cases}
0, & \text{if }p<k,\\
C, & \text{if }p=k.
\end{cases}
$$
In either case, $U(0)\in\mathbb C$.
Since $U(1)=\infty$ whereas $U(0)$ is finite,
the function $U$ is nonconstant.
However,
\begin{center}
$
V_n(\zeta)\xrightarrow{\chi}
\frac{b(0)}{\zeta^p}
$\ 
and \
$
M|a_n|^k\longrightarrow 0.
$\end{center}
Hence, applying Lemma \ref{lem:constant-limit}
with
$
P(\zeta)={\zeta^p}/{b(0)},
$
we conclude that $U$ is constant.
This is a contradiction.
The proof of the claim is complete.

\medskip

We now return to the limiting function $F$.
Since $F$ is constant, we distinguish the
following two possibilities.

\medskip
\noindent
\textit{Case 2.2.1. $F\equiv C\in\mathbb C$.}
In this case,
$
F_n(\zeta)=c_n^{p-k}f_n(c_n\zeta)
\xrightarrow{\chi}C
$
locally uniformly in $\mathbb C$.
Taking $d_n=c_n$ in the above claim, we have
$
\left|{c_n}/{d_n}\right|=1.
$
Thus, the existence of the finite constant limit
$F\equiv C$ contradicts the claim.
Hence, this case is impossible.

\medskip
\noindent
\textit{Case 2.2.2. $F\equiv\infty$.}
Recall that
$
f_n\longrightarrow 0
$
locally uniformly in the punctured disk $\Delta'$.
Define
$$
q_n(z)=z^{p-k}f_n(z).
$$
Since $p\leq k$ and each $f_n$ is zero-free,
the function $q_n$ is zero-free and meromorphic
in $\Delta$.
Moreover,
$
q_n\longrightarrow 0
$
locally uniformly in $\Delta'$.
We first show that, after passing to a
subsequence, there exist points $e_n\to 0$
such that
$
q_n(e_n)=1.
$
\smallskip

Suppose that no such subsequence exists.
Then there exists a fixed neighbourhood of
the origin in which $q_n$ omits the value $1$
for all sufficiently large $n$.
Consequently, the functions
$$
v_n(z)=\frac{1}{q_n(z)-1}
$$
are holomorphic in that neighbourhood.
Since $q_n\to 0$ locally uniformly on the
punctured disk, we have
$
v_n(z)\longrightarrow -1
$
uniformly on a sufficiently small fixed circle
centred at the origin.
By the maximum modulus principle, applied
to the holomorphic functions $v_n+1$,
the convergence extends uniformly throughout
the disk bounded by that circle.
Thus,
$
v_n\longrightarrow -1
$
locally uniformly in a neighbourhood of the
origin.

Since
$$
q_n=1+\frac{1}{v_n},
$$
we obtain
$
q_n\longrightarrow 0
$
locally uniformly in that neighbourhood.
Consequently,
$
f_n(z)=z^{k-p}q_n(z)\longrightarrow 0
$
locally uniformly there.
This contradicts the choice of the nonnormal
subsequence.
Therefore, after passing to a subsequence,
there exist points $e_n\to 0$ such that
$
q_n(e_n)=1.
$
We note that $e_n\neq 0$ for all sufficiently
large $n$.
Indeed, if $p<k$, then $q_n$ has a pole at
the origin, since $f_n$ is zero-free.
If $p=k$, then $q_n=f_n$, and
$
f_n(0)=F_n(0)\longrightarrow\infty,
$
because $F_n\xrightarrow{\chi}\infty$.
Thus, in either case, $q_n(0)\neq 1$ for
all sufficiently large $n$.
\smallskip

From the definition of $q_n$, it follows that
$
f_n(e_n)=e_n^{k-p}.
$
We next show that
$
\left|{e_n}/{c_n}\right|\longrightarrow\infty.
$
Indeed,
$$
\begin{aligned}
F_n\left(\frac{e_n}{c_n}\right)
&=c_n^{p-k}f_n(e_n)\\
&=c_n^{p-k}e_n^{k-p}\\
&=\left(\frac{e_n}{c_n}\right)^{k-p}.
\end{aligned}
$$
Suppose that $e_n/c_n$ remains bounded along
a subsequence.
Since $k-p\geq 0$, the right-hand side of the
above identity remains bounded.
On the other hand, since
$
F_n\xrightarrow{\chi}\infty
$
locally uniformly in $\mathbb C$, the left-hand
side tends spherically to infinity.
This is a contradiction.
Hence,
$$
\left|\frac{e_n}{c_n}\right|\longrightarrow\infty.
$$
In particular,
$
{c_n}/{e_n}\longrightarrow 0.
$
Define
\begin{center}
$
W_n(\zeta)=e_n^{p-k}f_n(e_n\zeta)
$ \
and \
$
T_n(\zeta)=e_n^ph_n(e_n\zeta).
$
\end{center}
Using $f_n(e_n)=e_n^{k-p}$, we obtain
$
W_n(1)=1.
$
Moreover,
$$
T_n(\zeta)=
\frac{b_n(e_n\zeta)}
{\displaystyle\prod_{j=1}^{s}
\left(\zeta-\frac{z_{n,j}}{e_n}\right)^{p_j}}.
$$
Since $|z_{n,j}|\leq |c_n|$, we have
$$
\left|\frac{z_{n,j}}{e_n}\right|
\leq
\left|\frac{c_n}{e_n}\right|
\longrightarrow 0
$$
for every $j=1,2,\ldots,s$.
Consequently,
$$
T_n(\zeta)\xrightarrow{\chi}
\frac{b(0)}{\zeta^p}
$$
locally uniformly in $\mathbb C$.
\smallskip

By the observation made at the beginning of
the proof,
$$
W_n^{(k)}(\zeta)=T_n(\zeta)\in\mathbb C
\quad\Longrightarrow\quad
|T_n(\zeta)|\leq M|e_n|^k|W_n(\zeta)|.
$$
Since $e_n\to 0$, the comparison constants
$M|e_n|^k$ are uniformly bounded and tend
to zero.
Moreover, the limiting target $b(0)/\zeta^p$
is holomorphic and zero-free in
$\mathbb C\setminus\{0\}$.
Thus, by Case 1, the sequence $\{W_n\}$ is
normal in $\mathbb C\setminus\{0\}$.
Passing to a subsequence, we may assume that
$
W_n\xrightarrow{\chi}W
$
locally uniformly in $\mathbb C\setminus\{0\}$.
Since $W_n(1)=1$ for every $n$, we obtain
$
W(1)=1.
$
Hence, $W\not\equiv 0$.
Since each $W_n$ is zero-free, it follows
from Lemma \ref{lem:extension} that the
convergence extends across the origin.
Consequently,
$
W_n\xrightarrow{\chi}W
$
locally uniformly in $\mathbb C$.
Since
$
T_n(\zeta)\xrightarrow{\chi}
{b(0)}/{\zeta^p}
$ \
and \
$
M|e_n|^k\longrightarrow 0,
$
Lemma \ref{lem:constant-limit} implies that
$W$ is constant.
As $W(1)=1$, it follows that
$
W\equiv 1.
$
Therefore,
$
e_n^{p-k}f_n(e_n\zeta)
\longrightarrow 1
$
locally uniformly in $\mathbb C$.
Since
$
{c_n}/{e_n}\longrightarrow 0,
$
we may apply the claim with $d_n=e_n$ and $C=1$.
This gives the required contradiction.
Thus, Case 2.2.2 is also impossible.
\smallskip

Combining Cases 2.2.1 and 2.2.2, we conclude that
$\{f_n\}$ is normal at the origin when $s\geq 2$.
This completes the proof of Case 2.2.
Hence, the induction on the multiplicity of
the poles of the limiting target function
is complete.
Combining Cases 1 and 2, we conclude that
$\mathcal F$ is normal at every point of $D$.
Therefore, $\mathcal F$ is normal in $D$.
This completes the proof of the theorem.
\end{proof}


\begin{proof}[Proof of Theorem~\ref{thm:hol}]
Since normality is a local property, it is sufficient
to show that $\mathcal F$ is normal at an arbitrary
point $z_0\in D$. Suppose, on the contrary, that $\mathcal F$ is not
normal at $z_0$.
Since all the zeros of the functions $f_n$ have
multiplicity at least $k+2$, by
Lemma \ref{lem:zp}, 
 there exist a sequence of functions
from $\mathcal F$, let us denote it by $f_n$ after renumbering, a sequence of points $z_n\to z_0$,
and a sequence of positive real numbers $\rho_n\to 0$
such that
$$
g_n(\zeta)=\rho_n^{-k}f_n(z_n+\rho_n\zeta)
\xrightarrow{\chi}g(\zeta)
$$
locally uniformly in $\mathbb C$, where $g$ is a
nonconstant meromorphic function of finite order,
all of whose zeros have multiplicity at least $k+2$.
\smallskip

From the definition of $g_n$, by differentiating
$k$ times with respect to $\zeta$, we obtain
$$
\begin{aligned}
g_n^{(k)}(\zeta)
=\rho_n^{-k}\rho_n^k
f_n^{(k)}(z_n+\rho_n\zeta)
=f_n^{(k)}(z_n+\rho_n\zeta).
\end{aligned}
$$
Set
$
H_n(\zeta)=h_n(z_n+\rho_n\zeta).
$
We first show that
$
H_n(\zeta)\longrightarrow h(z_0)
$
locally uniformly in $\mathbb C$.
\smallskip

Let $K$ be an arbitrary compact subset of $\mathbb C$.
Since $z_n\to z_0$ and $\rho_n\to 0$, we have
$
z_n+\rho_n\zeta\longrightarrow z_0
$
uniformly for $\zeta\in K$.
Choose a sufficiently small closed disk
$\overline{\Delta(z_0,r)}\subset D$.
For all sufficiently large $n$, we have
$
z_n+\rho_n\zeta\in\overline{\Delta(z_0,r)}
$
for every $\zeta\in K$.
Now,
$$
\begin{aligned}
 |h_n(z_n+\rho_n\zeta)-h(z_0)|
 \leq
|h_n(z_n+\rho_n\zeta)-h(z_n+\rho_n\zeta)|
+
|h(z_n+\rho_n\zeta)-h(z_0)|.
\end{aligned}
$$
Since $h_n\to h$ locally uniformly in $D$, the first
term on the right-hand side tends to zero uniformly
for $\zeta\in K$.
Furthermore, by the continuity of $h$ at $z_0$,
the second term also tends to zero uniformly for
$\zeta\in K$.
Consequently,
$
H_n(\zeta)\longrightarrow h(z_0)
$
locally uniformly in $\mathbb C$.
Since $h$ is a non-vanishing holomorphic function
in $D$, we have
$
h(z_0)\neq 0.
$

\smallskip

Let $\mathcal P_g$ denote the set of poles of $g$.
Since
$
g_n\xrightarrow{\chi}g
$
locally uniformly in $\mathbb C$, the convergence
is ordinary locally uniform in
$\mathbb C\setminus\mathcal P_g$.
In particular, on every compact subset of
$\mathbb C\setminus\mathcal P_g$, the functions $g_n$
are holomorphic in a neighbourhood of that compact
set for all sufficiently large $n$.
Therefore we have
$
g_n^{(k)}(\zeta)\longrightarrow g^{(k)}(\zeta)
$
locally uniformly in
$\mathbb C\setminus\mathcal P_g$.
Combining this with the locally uniform convergence
of $H_n$ to $h(z_0)$, we obtain
$$
\begin{aligned}
g_n^{(k)}(\zeta)-H_n(\zeta)
&=f_n^{(k)}(z_n+\rho_n\zeta)
-h_n(z_n+\rho_n\zeta)\\
&\longrightarrow g^{(k)}(\zeta)-h(z_0)
\end{aligned}
$$
ordinarily locally uniformly in
$\mathbb C\setminus\mathcal P_g$.

\smallskip

Since $g$ is a nonconstant meromorphic function
in $\mathbb C$, all of whose zeros have multiplicity
at least $k+2$, and since $h(z_0)\neq 0$, it follows
from Lemma \ref{lem:multiple-zero-value} that
$
g^{(k)}-h(z_0)\not\equiv 0,
$
and there exists a point $\zeta_0\in\mathbb C$
such that
$
g^{(k)}(\zeta_0)=h(z_0).
$
We observe that $\zeta_0$ cannot be a pole of $g$.
Indeed, if $\zeta_0$ were a pole of $g$ of
multiplicity $q\geq 1$, then it would be a pole
of $g^{(k)}$ of multiplicity $q+k$.
This would contradict the fact that
$
g^{(k)}(\zeta_0)=h(z_0)\in\mathbb C.
$
Hence,
$
g(\zeta_0)\neq\infty.
$
Since $g^{(k)}-h(z_0)\not\equiv 0$, its zeros
are isolated.
Therefore, we may choose a sufficiently small
positive number $\delta$ such that $g$ is holomorphic
in a neighbourhood of
$\overline{\Delta(\zeta_0,\delta)}$ and $\zeta_0$
is the only zero of $g^{(k)}-h(z_0)$ in this
closed disk.
In particular,
$$
g^{(k)}(\zeta)-h(z_0)\neq 0
\quad\text{on }|\zeta-\zeta_0|=\delta.
$$
Since
$
g_n^{(k)}-H_n\longrightarrow g^{(k)}-h(z_0)
$
uniformly on $\overline{\Delta(\zeta_0,\delta)}$,
Hurwitz's theorem implies that there exist points
$\zeta_n\to\zeta_0$ such that
$
g_n^{(k)}(\zeta_n)-H_n(\zeta_n)=0
$
for all sufficiently large $n$.
Equivalently,
$
g_n^{(k)}(\zeta_n)=H_n(\zeta_n).
$
By the definitions of $g_n$ and $H_n$, it follows that
$
f_n^{(k)}(z_n+\rho_n\zeta_n)
=h_n(z_n+\rho_n\zeta_n).
$
Since $z_n\to z_0$, $\rho_n\to 0$ and
$\zeta_n\to\zeta_0$, we have
$
z_n+\rho_n\zeta_n\longrightarrow z_0.
$
In particular, $z_n+\rho_n\zeta_n\in D$
for all sufficiently large $n$.
Therefore, by the comparison condition in the
hypothesis of the theorem, we obtain
$
|h_n(z_n+\rho_n\zeta_n)|
\leq M|f_n(z_n+\rho_n\zeta_n)|.
$
\smallskip

On the other hand, from the definition of $g_n$,
we have
$
f_n(z_n+\rho_n\zeta_n)
=\rho_n^kg_n(\zeta_n).
$
Consequently,
$
|h_n(z_n+\rho_n\zeta_n)|
\leq M\rho_n^k|g_n(\zeta_n)|.
$
Since $g(\zeta_0)\neq\infty$, the convergence
$g_n\to g$ is ordinary locally uniform in a
neighbourhood of $\zeta_0$.
Moreover, since $\zeta_n\to\zeta_0$, we have
$
g_n(\zeta_n)\longrightarrow g(\zeta_0).
$
In particular, the sequence $\{|g_n(\zeta_n)|\}$
is bounded.
Since $\rho_n\to 0$ and $k\geq 1$, it follows that
$
M\rho_n^k|g_n(\zeta_n)|\longrightarrow 0.
$
\smallskip

Furthermore, since
$
H_n(\zeta)\longrightarrow h(z_0)
$
locally uniformly in $\mathbb C$ and
$\zeta_n\to\zeta_0$, we obtain
$
h_n(z_n+\rho_n\zeta_n)
=H_n(\zeta_n)\longrightarrow h(z_0).
$
Thus,
$
|h_n(z_n+\rho_n\zeta_n)|
\longrightarrow |h(z_0)|.
$
Letting $n\to\infty$ in the inequality
$
|h_n(z_n+\rho_n\zeta_n)|
\leq M\rho_n^k|g_n(\zeta_n)|,
$
we obtain
$
|h(z_0)|\leq 0.
$
Consequently,
$
h(z_0)=0.
$
This contradicts the hypothesis that $h$ is
non-vanishing in $D$.
Hence, our assumption that $\mathcal F$ is not
normal at $z_0$ is false.
Therefore, $\mathcal F$ is normal at $z_0$.
Since $z_0$ was an arbitrary point of $D$, we conclude
that $\mathcal F$ is normal throughout $D$.
This completes the proof of the theorem.
\end{proof}


\begin{thebibliography}{88}

\bibitem{Hayman}
W. K. Hayman, \emph{Picard values of meromorphic functions and their derivatives},
Ann. Math.  70(1) (1959),  9--42.

\bibitem{Gu}
Y. Gu, \emph{A criterion of normality of families of meromorphic functions}, Sci. Sinica, (Special issue I on Math.): (1979), 267--274.


\bibitem{Pang-Zalcman}
X. Pang and L. Zalcman, \emph{Normal families and shared values}, Bull. London Math. Soc., 32 (2000), 325--331.
\bibitem{Schwick}
W. Schwick, \emph{Exceptional functions and normality}, Bull. London Math. Soc., 29(4), (1997), 425--432.

\bibitem{WangFang}
Y. F. Wang  and M. L. Fang, 
  \emph{Picard values and normal families  of meromorphic functions with
             multiple zeros}, Acta Math. Sin. (Engl. Ser.), 14, (1998), 17--26.


\bibitem{Wei}
D. Wei, F. Li, and Y. Xu, \emph{Normality and the sequence of exceptional functions}, Houston J. Math., 51(3), (2025), 483--500.

\bibitem{Xu05}
Y. Xu, \emph{Picard values and derivatives of meromorphic functions}, Kodai Math. J., 28(1), (2005)
99--105.

\bibitem{Yang}
L. Yang, \emph{Normality for families of meromorphic functions} Sci. Sinica Ser. A, 29(12), (1986), 1263--1274.
 
 \bibitem{Yang14}
P. Yang and X. J. Liu, \emph{On the $k$th derivatives of meromorphic functions
and rational functions},
\textit{J. East China Normal Univ. (Natur. Sci.)},
2014, No. 4, 8--17. Article ID:  1000-5641(2014)04-0008-10
 
\end{thebibliography}
\end{document}